\documentclass[11pt,reqno]{amsart}
\usepackage[hmargin=1in,vmargin=.95in,headheight=15pt]{geometry}
\usepackage[T1]{fontenc}
\usepackage{amsmath,amssymb,mathtools,microtype}
\usepackage{xcolor,needspace}
\definecolor{ink}{RGB}{22,67,105}
\usepackage[colorlinks=true,linkcolor=ink,citecolor=ink,urlcolor=ink]{hyperref}
\newtheorem{theorem}{Theorem}[section]
\newtheorem{lemma}[theorem]{Lemma}
\newtheorem{corollary}[theorem]{Corollary}
\newtheorem{proposition}[theorem]{Proposition}
\newcommand{\Z}{\mathbb Z}
\newcommand{\Q}{\mathbb Q}
\newcommand{\R}{\mathbb R}
\newcommand{\A}{\mathbb A}
\newcommand{\E}{\mathcal E}
\newcommand{\F}{\mathcal F}
\newcommand{\T}{\boldsymbol T}
\newcommand{\bz}{\boldsymbol z}
\newcommand{\Zb}{\boldsymbol Z}
\newcommand{\be}{\boldsymbol e}
\newcommand{\ba}{\boldsymbol a}
\newcommand{\bx}{\boldsymbol x}
\newcommand{\by}{\boldsymbol y}
\newcommand{\bq}{\boldsymbol q}
\newcommand{\bp}{\boldsymbol p}
\newcommand{\bell}{\boldsymbol\ell}
\newcommand{\eps}{\varepsilon}
\newcommand{\wh}{\widehat}
\newcommand{\floor}[1]{\lfloor #1\rfloor}
\newcommand{\dist}[1]{\left\Vert #1\right\Vert_{\Z}}
\DeclareMathOperator{\rank}{rank}
\DeclareMathOperator{\Span}{span}
\DeclareMathOperator{\im}{im}
\numberwithin{equation}{section}
\allowdisplaybreaks[2]
\makeatletter
\renewcommand{\subsection}{\@startsection{subsection}{2}%
  \z@{.7\linespacing\@plus.25\linespacing}{.28\linespacing}%
  {\normalfont\bfseries\raggedright}}
\makeatother
\hypersetup{
  pdftitle={A weighted subspace theorem for lacunary series and Diophantine exponents of U\string_m-numbers},
  pdfauthor={Mo Li and Ziwei Hong},
  bookmarksnumbered=true,bookmarksopen=true,bookmarksopenlevel=1}

\title[Weighted approximation at lacunary series]{A weighted subspace theorem for lacunary series\\
and Diophantine exponents of $U_m$-numbers}
\author{Mo Li}
\address[Mo Li]{The Chinese University of Hong Kong, Shenzhen, China}
\email{\href{mailto:limof1995@gmail.com}{limof1995@gmail.com}}
\author{Ziwei Hong}
\address[Ziwei Hong]{School of Mathematics, Renmin University of China, Beijing, China\newline
\hspace*{\parindent}School of Mathematics and Statistics, University of New South Wales, Sydney, Australia}
\email{\href{mailto:hongziwei@live.com}{hongziwei@live.com}}
\date{20 December 2026}
\keywords{Subspace Theorem, lacunary series, Diophantine approximation, Mahler's classification, linear recurrences}
\subjclass[2020]{Primary 11J82, 11J13. Secondary 11J68, 11B37}
\begin{document}
\begin{abstract}
For every real algebraic number $\alpha$ of degree $m\ge2$,
the number $\xi=\alpha+\sum_{j\ge1}10^{-j!}$ satisfies
$w_n(\xi)=n$ for $1\le n<m$ and $w_m(\xi)=\infty$.
This answers a question of Bugeaud. We prove a weighted subspace
theorem over the field generated by the real algebraic numbers and
the series $\sum_j c_j a^{-v_j}$, where $a>1$ is rational, the
$c_j$ are bounded integers and the common sequence of positive
integers satisfies $v_{j+1}/v_j\to\infty$. Volumes of sections over
the field generated by the series alone determine the lower growth
exponent of the first successive minimum. The proof uses Laurent
monomials and the product formula to cancel the contribution of
the last term of a truncation.
\end{abstract}
\maketitle

\section{Introduction}

Bugeaud \cite[Problem 2.9.16]{Survey} asked whether, for each
$m\ge2$, a real $U_m$-number can attain Dirichlet's lower bounds
simultaneously in all degrees below $m$. Every translate of
Liouville's constant by a real algebraic number of degree $m$
has this property.

For a transcendental real number $\theta$ and $n\ge1$, let
$w_n(\theta)$ and $w_n^*(\theta)$ be the suprema of the real $w$
for which the respective inequalities
\begin{align*}
 0<|P(\theta)|&\le X^{-w},
   &P\in\Z[Y],\quad \deg P\le n,\quad H(P)&\le X,\\
 0<H(\beta)|\theta-\beta|&\le X^{-w},
   &\beta\in\overline{\Q}\cap\R,\quad [\Q(\beta):\Q]\le n,\quad H(\beta)&\le X
\end{align*}
have solutions for arbitrarily large $X$. Here $H(P)$ is the
largest absolute value of a coefficient and $H(\beta)$ is the
height of the primitive minimal polynomial of $\beta$. Requiring
solutions for every sufficiently large $X$ defines $\wh w_n$ and
$\wh w_n^*$. Dirichlet's theorem gives $w_n(\theta)\ge n$.
For $m\ge2$, $\theta$ is a $U_m$-number if $w_{m-1}(\theta)<w_m(\theta)=\infty$.

\begin{theorem}\label{answer}
Let $\alpha$ be a real algebraic number of degree $m\ge2$, and put
$L=\sum_{j\ge1}10^{-j!}$ and $\xi=\alpha+L$. For every $n\ge1$,
\begin{align}
 w_n(\xi)=w_n^*(\xi)&=
   \begin{cases} n & \text{if }n<m,\\ \infty & \text{if }n\ge m,\end{cases}
                                                     \label{mainw}\\
 \wh w_n(\xi)&=n,\qquad \wh w_n^*(\xi)=\min(n,m).\label{mainu}
\end{align}
\end{theorem}

Aln{\i}a\c c{\i}k \cite{Aln} constructed $U_m$-numbers with $w_1=1$,
settling the case $m=2$. For $1\le n<m$, Aln{\i}a\c c{\i}k,
Avc{\i} and Bugeaud \cite{AAB} obtained examples with
$w_n^*\le m+n-1$, and W.~M. Schmidt \cite{SchU} obtained the
same bounds for $w_n$. See also \cite[(2.40)]{Survey} and
\cite[pp.~4--5]{Schld}. Chaves and Marques \cite[Theorem 1 of v1]{CM}
stated that both $\alpha+L$ and $\alpha L$ are $U_m$-numbers.
For the translate, \eqref{mainw} determines all the finite exponents.
We use the preprint numbering for Schleischitz's results throughout.

\subsection{A volume criterion}\label{geomintro}
Fix a strictly increasing sequence of positive integers $(v_j)$
with $v_{j+1}/v_j\to\infty$. Set $\A=\overline{\Q}\cap\R$ and
\begin{equation}\label{field}
 \E=\Q\left(\sum_{j\ge1}c_j a^{-v_j}:
       a\in\Q,\ a>1,\ (c_j)_{j\ge1}\text{ a bounded integer sequence}\right),
       \qquad \F=\A\E .
\end{equation}
All generators share the same exponents. By Lemma~\ref{algind},
$\E$ is purely transcendental over $\Q$ and every element of
$\E\setminus\Q$ is a Liouville number.

Let $L_1,\ldots,L_u$ span the dual of $\F^d$. For real weights
$\ba=(a_1,\ldots,a_u)$ consider
\[
 \mathcal C(B)=\{\bx\in\R^d: |L_i(\bx)|\le B^{a_i}
                           \text{ for }1\le i\le u\},\qquad B\ge1.
\]
By Theorem~\ref{weighted}, $B^{o(1)}\mathcal C(B)$ contains a
nonzero integer point along some sequence $B\to\infty$ if and
only if some nonzero $\E$-subspace $W\subseteq\E^d$ satisfies
\begin{equation}\label{volumecriterion}
 \liminf_{B\to\infty}
 \operatorname{vol}_{W_\R}\bigl(\mathcal C(B)\cap W_\R\bigr)>0 ,
\end{equation}
where $W_\R$ is the real span of $W$. Each limiting direction
lies in such a $W_\R$. The section has volume $\asymp_W B^{\mu_{\ba}(W)}$,
where $\mu_{\ba}(W)$ is the least total weight of a basis of the
dual of $W_\R$ chosen from the restricted forms. The first successive
minimum of $\mathcal C(B)$ with respect to $\Z^d$ satisfies
\[
 \liminf_{B\to\infty}\frac{\log\lambda_1(B)}{\log B}
       =-\max_{0\ne W\subseteq\E^d}\frac{\mu_{\ba}(W)}{\dim W}.
\]
For all forms and weights, the quotient converges to this limit along $B_j=\exp(\sqrt{v_jv_{j+1}})$.

For $v_j=j!$ we have $L\in\E$ and $[\E(\xi):\E]=m$.
Consider polynomials of degree at most $n<m$ with $H(P)\le B$
and $|P(\xi)|\le B^{-n-\eps}$, where $\eps>0$. On every
$k$-dimensional $\E$-subspace with $k>0$, evaluation at $\xi$
is nonzero. Together with $k-1$ coefficient forms it gives a
basis of least total weight. Thus
\[
 \frac{\mu_{\ba}(W)}{k}=1-\frac{n+1+\eps}{k},\qquad
 \liminf_{B\to\infty}\frac{\log\lambda_1(B)}{\log B}
                         =\frac{\eps}{n+1}.
\]
Here $k=n+1$ maximizes $\mu_{\ba}(W)/k$. Thus $\lambda_1(B)>1$
for all large $B$, proving $w_n(\xi)\le n$. In degree $m$ the kernel
over $\E$ is the line spanned by $f_\alpha(Y-L)$, where $f_\alpha$
is the monic minimal polynomial of $\alpha$ over $\Q$.

\subsection{Truncation and lifting in degree one}\label{linearcase}
Put $Q_j=10^{j!}$, $L_j=\sum_{i\le j}Q_i^{-1}=A_j/Q_j$ in lowest
terms and $\beta_j=\alpha+L_j$. Since $Q_{j+1}=Q_j^{j+1}$,
$H(\beta_j)\ll Q_j^m$ and $|\xi-\beta_j|\asymp Q_{j+1}^{-1}$,
these approximants give $w_m^*(\xi)=w_m(\xi)=\infty$.

For the upper bounds the height $B=H(P)$ is prescribed. If
$\deg P\le n<m$, taking norms in $\Q(\alpha)$ and applying the
mean value theorem give
\begin{equation}\label{normloss}
 |P(\beta_j)|\gg B^{1-m}Q_j^{-mn},\qquad
 |P(\xi)-P(\beta_j)|\ll B/Q_{j+1}.
\end{equation}
Indeed, a fixed integer multiple of $Q_j^n P(\beta_j)$ is a
nonzero algebraic integer, and the other conjugates of
$P(\beta_j)$ are $O(B)$. Even with $Q_j=B^{o(1)}$ the norm
bound is too weak for $n<m-1$. At $B\asymp Q_j$ the preceding
truncation has error bound of order one, while the denominator
of $L_j$ is already comparable to $B$.

To see how to handle these heights, we prove $w_1(\xi)=1$.
Suppose $P(Y)=p+qY$ satisfies $|P(\xi)|\le B^{-1-\eps}$ along
a sequence $B=\max(|p|,|q|)\to\infty$. Fix $R>2+\eps$ and take
$j$ maximal with $Q_j\le B^R$. Then
\[
       L=e+z+O(B^{-R}),\qquad e=L_{j-1},\qquad z=Q_j^{-1}.
\]
Thus $|qP(\alpha+e+z)|\ll B^{-\eps}$. We have
$H(e)=Q_j^{1/j}=B^{o(1)}$, but $H(z)$ can be as large as $B^R$.

For a fixed positive integer $u$ introduce the coordinates
\[
      U_{rs}=e^rz^s p,\qquad V_{rs}=e^rz^s q
                    \qquad(0\le r,s\le u).
\]
At infinity replace each $U_{rs}$ with $r,s<u$ by
\begin{equation}\label{toyshift}
 U_{rs}+\alpha V_{rs}+V_{r+1,s}+V_{r,s+1}
             =e^rz^s P(\alpha+e+z).
\end{equation}
Retain the other coordinates. These forms are independent since
each $U_{rs}$ occurs exactly once. At $2$ and $5$ use the original
coordinates. For each pair $(r,s)$ the powers of $z$ cancel by
$|z|\,|z|_2\,|z|_5=1$, and the powers of $e$ cost $B^{o(1)}$.
The $u^2$ interior pairs contribute at most $B^{-\eps+o(1)}$
each, the $2u+1$ boundary pairs at most $B^{2+o(1)}$ each.
The product is at most $B^{-\eps u^2+2(2u+1)+o(1)}$.

Choose $u$ large enough to make the exponent negative.
Clearing denominators by a power of ten preserves the product
and gives integral vectors of norm at most $B^{O_u(1)}$.
Schlickewei's Subspace Theorem \cite[Theorem 4.1]{Schlick}
gives a fixed rational relation on a subsequence,
\[
             A(e,z)p+D(e,z)q=0,\qquad A,D\in\Q[T,Z],
\]
with $A,D$ not both zero. Cancel the largest common power of $Z$,
divide by $q$ and pass to the limit. Since $p/q\to-\xi$,
$D(L,0)=\xi A(L,0)$. Transcendence of $L$ prevents both
coefficients from vanishing. Thus $\alpha=\xi-L\in\Q(L)$,
a contradiction.

\subsection{Relation to earlier work}
As in Ru and Vojta \cite{RV}, we adjoin monomials in the varying
coefficients. Their moving target theorem requires the logarithmic
heights of the hyperplanes to be negligible compared with that of
the point. At $B\asymp Q_j$ this fails, since
\[
 h([1:\alpha+L_j])=\log Q_j+O_\alpha(1),\qquad h([p:q])\le\log B.
\]
The lift \eqref{toyshift} gives fixed algebraic forms for
Schlickewei's theorem. For several rational bases the last terms
are Laurent monomials in $p^{-v_j}$. In Lemma~\ref{lift} we order
the blocks by weight and complete a basis in each block, so each
Laurent monomial occurs equally often at every place. We then
extract a limiting subspace satisfying \eqref{volumecriterion}.

Breuillard and de Saxc\'e \cite[Theorem 3]{BdS} determine the
growth rates of all successive minima along diagonal orbits for
almost every point of an analytic family with Zariski closure
defined over $\overline{\Q}$, including a single algebraic matrix.
Theorem~\ref{weighted} gives the lower exponent of the first minimum
for each fixed system over $\F$, using subspaces defined over $\E$.

Section~\ref{wsec} uses the limiting directions to prove the
uniform estimates in Theorem~\ref{answer}. Under growth conditions
on prescribed approximants, Bilu and Marques \cite[Theorem 3.1]{BM}
bound the distance to other algebraic numbers of degree at most
$m$ from below. For rational functions of a single series,
Section~\ref{rigidsec} identifies a factor of each exceptionally
small polynomial, even in degrees above $m$.
Sections~\ref{matsec} and~\ref{digitsec} apply the weighted
criterion to multiplicative approximation and common recurrences
of digit expansions.

\section{A weighted subspace theorem for lacunary series}\label{weightsec}

\subsection{Generators}
For each base in a finite collection of series from \eqref{field},
choose a basis among the coefficient sequences for their $\Q$-span
modulo sequences of finite support. Denote the corresponding sums
by $\bell=(\ell_1,\ldots,\ell_h)$. Each original series is a rational
affine combination of the $\ell_i$. If $h=0$, adjoin a series with
infinitely many nonzero coefficients.

\begin{lemma}\label{algind}
The numbers $\ell_1,\ldots,\ell_h$ are algebraically independent
over $\A$. Their truncations $\bell_j$ at index $j$ have a common
denominator of size at most $\exp(O(v_j))$ and satisfy
\begin{equation}\label{tail}
           |\bell-\bell_j|_\infty\ll\exp(-c v_{j+1})
\end{equation}
for some $c>0$.
\end{lemma}

For related results on algebraic independence see Adams \cite{Ad},
Bundschuh and Wylegala \cite{BW}, Nishioka \cite[Theorem 1]{Nis}
and, for a fixed base, Dalpizol \cite{Dal}.

\begin{proof}
The product of the reduced numerators raised to $v_j$ clears
denominators. Summing geometric tails gives \eqref{tail}.

Suppose that $P(\bell)=0$ for some nonzero $P\in\Q[\T]$ of least
total degree. For all large $j$ we have $P(\bell_j)=0$. Indeed,
a nonzero value would have absolute value at least $\exp(-O(v_j))$,
whereas \eqref{tail} gives $|P(\bell_j)|\ll\exp(-c v_{j+1})$.

Let $a$ be the smallest base on which $P$ depends and $I$ the
indices with this base. Along any subsequence on which the $j$th
coefficients $(c_{i,j})_{i\in I}$ equal a fixed vector $(c_i)_{i\in I}$,
we have
\[
 0=\lim_{j\to\infty}a^{v_j}
     \bigl(P(\bell_j)-P(\bell_{j-1})\bigr)
    =\sum_{i\in I}c_i\,\frac{\partial P}{\partial T_i}(\bell).
\]
The finitely many recurring vectors span $\Q^I$, since otherwise
a nontrivial rational combination of the sequences would vanish
eventually. Thus all these partial derivatives vanish at $\bell$,
contradicting minimality. Taking norms gives independence over $\A$.
\end{proof}

Choosing bases simultaneously shows that $\E$ is purely transcendental
over $\Q$, of transcendence degree continuum even for one base since
each class modulo finite support is countable. Every finite subset
of $\F$ lies in $K(\bell)$ for some real number field $K$. For
nonconstant $F\in\Q(\T)$, \eqref{tail} gives rational approximants
$F(\bell_j)$ to $F(\bell)$ of arbitrarily high order. Hence every
element of $\E\setminus\Q$ is a Liouville number. See \cite{Kum,KTW}
for Liouville fields and fields of $U$-numbers.

\subsection{Volumes and the first successive minimum}
In the notation of Section~\ref{geomintro}, write
\[
 \mu_{\ba}(W)=\min_I\sum_{i\in I}a_i,\qquad
 \lambda_1(B)=\min_{0\ne\bx\in\Z^d}\max_{1\le i\le u} B^{-a_i}|L_i(\bx)|.
\]
Here $I$ runs over bases of the dual of $W_\R$ formed by restrictions
of the $L_i$. For every nonzero $\E$-subspace $W\subseteq\E^d$,
\begin{equation}\label{volumegrowth}
 \operatorname{vol}_{W_\R}\bigl(\mathcal C(B)\cap W_\R\bigr)
                   \asymp_W B^{\mu_{\ba}(W)}.
\end{equation}
Indeed, select forms in increasing order of weight whenever they
increase the rank over $\F$. This gives a basis of least weight
and a parallelepiped of volume proportional to $B^{\mu_{\ba}(W)}$.
Each omitted form is a combination of selected forms of no greater
weight, so a fixed contraction satisfies all the inequalities.

\begin{theorem}[Weighted subspace theorem]\label{weighted}
Let $L_1,\ldots,L_u$ span the dual of $\F^d$ and let
$\ba\in\R^u$. The following assertions are equivalent.
\begin{enumerate}
\item Along some sequence $B\to\infty$ there are nonzero
$\bx\in\Z^d$ such that
\begin{equation}\label{box}
                      |L_i(\bx)|\le B^{a_i+o(1)}
                        \qquad(1\le i\le u).
\end{equation}
\item There exists a nonzero $\E$-subspace $W\subseteq\E^d$
with $\mu_{\ba}(W)\ge0$.
\end{enumerate}
For each accumulation point of $\bx/|\bx|_\infty$ in \textup{(1)},
one may choose $W$ in \textup{(2)} so that $W_\R$ contains that point.
Conversely, if \textup{(2)} holds, then \eqref{box} has a nonzero
integral solution for every sufficiently large term of the sequence
\begin{equation}\label{mid}
                       B_j=\exp\sqrt{v_jv_{j+1}} .
\end{equation}
Moreover, for every $\ba$,
\begin{equation}\label{firstminimum}
 \liminf_{B\to\infty}\frac{\log\lambda_1(B)}{\log B}
 =\lim_{j\to\infty}\frac{\log\lambda_1(B_j)}{\log B_j}
 =-\max_{0\ne W\subseteq\E^d}\frac{\mu_{\ba}(W)}{\dim W},
\end{equation}
where the maximum is over $\E$-subspaces.
\end{theorem}

For $v_j=j!$, give $x$ and $Lx-y$ weights $1$ and $-w$, with $w>1$.
The minimum weight is $1-w$ on the full space and $-w$ on every
rational line. Yet the points $(Q_j,A_j)$ satisfy \eqref{box} for
$B=Q_j$ and all large $j$, since $|Q_jL-A_j|\asymp Q_j^{-j}$.
No finite union of proper real subspaces contains these points.
Their directions converge to the line spanned by $(1,L)$, which
is defined over $\E$ and has minimum weight $1$.

In this example the lower limit in \eqref{firstminimum} is $-1$.
For $T_j=Q_j^{2/(1+w)}$, however, we have
\[
                 \lambda_1(T_j)\asymp Q_j/T_j=T_j^{(w-1)/2}.
\]
Indeed, $(Q_j,A_j)$ gives the upper bound. For the lower bound
we need only consider nonzero integral pairs with $|x|<Q_j/2$.
Since $(A_j,Q_j)=1$, we have $|L_jx-y|\ge Q_j^{-1}$, while
$|(L-L_j)x|=o(Q_j^{-1})$. Hence
$T_j^w|Lx-y|\gg T_j^w/Q_j=Q_j/T_j$.

\begin{proof}[Proof of Theorem~\ref{weighted}, \textup{(2)} $\Rightarrow$ \textup{(1)}]
By \eqref{mid}, $v_j=o(\log B_j)$ and $\log B_j=o(v_{j+1})$.
Let $C$ have as columns an $\E$-basis of $W$, with $k=\dim W$.
Write $C$ and $L_i$ over $\Q(\bell)$ and $K(\bell)$, respectively,
and specialize at $\bell_j$ to obtain $C_j$ and $L_{i,j}$.
By Lemma~\ref{algind}, every minor of $(L_i C)_i$ vanishing at
$\bell$ vanishes identically. The others stay bounded away from
zero. Thus the same greedy basis $I$ works for all large $j$, with
uniformly bounded coefficients for the omitted forms.

The body in $\R^k$ defined by
\[
                 |L_{i,j} C_j\by|\le C_0 B_j^{a_i}
                                  \qquad (i\in I)
\]
has volume $\gg C_0^k B_j^{\mu_{\ba}(W)}$. Since $\mu_{\ba}(W)\ge0$,
Minkowski's theorem gives a nonzero $\by\in\Z^k$ for a sufficiently
large fixed $C_0$. The inverse of the selected matrix is uniformly
bounded, so $|\by|_\infty\le B_j^{O(1)}$. Let $D_j$ be a common
denominator of $C_j$ of size $\exp(O(v_j))=B_j^{o(1)}$.
Then $\bx=D_j C_j\by$ is a nonzero integer vector satisfying
\eqref{box} with $L_{i,j}$ in place of $L_i$. By \eqref{tail},
$|(L_i-L_{i,j})(\bx)|\ll B_j^{-A}$ for each fixed $A>0$.
This proves \eqref{box}.
\end{proof}

\subsection{Truncation at a prescribed scale}
For necessity the solutions prescribe $B$. We use Schlickewei's
Subspace Theorem \cite[Theorem 4.1]{Schlick} in the form of
\cite[Theorem E.10]{Book}. Let $M_1,\ldots,M_l$ be independent
linear forms in $l\ge2$ variables with real algebraic coefficients,
and let $S$ be a finite set of primes. Normalize $|p|_p=p^{-1}$. For each $\eps>0$, the
nonzero integer vectors $\by$ satisfying
\begin{equation}\label{st}
       \prod_{i=1}^l|M_i(\by)|\prod_{p\in S}\prod_{i=1}^l |y_i|_p
                          \le |\by|_\infty^{-\eps}
\end{equation}
lie in a finite union of proper rational subspaces. In dimension
one the product formula bounds the left hand side away from zero.
In every dimension the product is invariant under multiplication
of $\by$ by a rational $S$-unit.

Let $B\to\infty$, fix $R>0$, and choose $j$ maximal with
$v_j\le R\log B$. Put $\be=\bell_{j-1}$. Since
$v_{j-1}=o(v_j)$, the coordinates of $\be$ have height $B^{o(1)}$.
Let $S$ consist of all primes dividing a numerator or denominator
of the bases $a(i)$ of the $\ell_i$, and set $z_p=p^{-v_j}$
for $p\in S$. Passing to a subsequence, we may assume that the
coefficients $c_{i,j}$ are fixed. By \eqref{tail},
\begin{equation}\label{split}
 \bell=\be+\boldsymbol\Delta(\bz)+O(B^{-cR}),\qquad
 \Delta_i(\Zb)=c_{i,j}\prod_{p\in S}Z_p^{\operatorname{ord}_p a(i)} .
\end{equation}
Both $\be$ and $\bz$ have denominators supported on $S$.

Order the Laurent monomials $\Zb^{\boldsymbol j}$,
$\boldsymbol j\in\Z^S$, by their weights
\[
       \omega(\boldsymbol j)=\sum_{p\in S}j_p\log p,\qquad
       \bz^{\boldsymbol j}=\exp(-v_j\omega(\boldsymbol j)).
\]
Unique factorization makes these weights distinct. A nonzero
$\Delta_i$ has weight $\log a(i)>0$. In a nonzero Laurent
polynomial over $K(\T)$ the term of least weight dominates upon
specialization at $(\be,\bz)$, since its coefficient tends to a
nonzero limit by Lemma~\ref{algind}. In particular every fixed
nonzero element of $K(\T,\Zb)$ is eventually defined and nonzero
at $(\be,\bz)$. The only monomial of weight zero is $1$.

\subsection{The Laurent monomial lift}
For the base $3/2$, the last term involves $Z_3/Z_2$. Multiplying
by it decreases one exponent but increases the weight. Ordering the
blocks by weight lets us make several replacements of the type
\eqref{toyshift} while preserving independence and the multiplicity
of each monomial at every place.

\begin{lemma}[Laurent monomial lift]\label{lift}
Let $\by\in\Q^k$ vary along the sequence in \eqref{split}, with
$|\by|_\infty\le B^{O(1)}$. Suppose that its coordinates have a
common denominator $D D'$ with $D\le B^{O(1)}$ supported on $S$
and $D'\le B^{o(1)}$. Assume that for every nonzero row
$A\in\Q(\T,\Zb)^{1\times k}$ the equality
$A(\be,\bz)\by=0$ holds only finitely often.

Let $M$ be a $k\times k$ matrix of Laurent polynomials in $\Zb$
over $K[\T]$. Suppose that every monomial occurring in $M$ has
nonnegative weight and that its constant matrix $M_0(\T)$ in
$\Zb$ is invertible over $K(\T)$. If
\[
 |(M(\be,\bz)\by)_i|\le B^{a_i+o(1)},\qquad
 \prod_{p\in S}|y_i|_p\le B^{-b_i+o(1)}
                         \qquad(1\le i\le k),
\]
then $\sum_{i=1}^k a_i\ge\sum_{i=1}^k b_i$.
\end{lemma}

In Theorem~\ref{weighted} we take $b_i=0$. In Section~\ref{rigidsec}
the $b_i$ record the divisibility of the coordinates.

\begin{proof}
Write $s=|S|$, $l=h+s$, and fix a large integer $u$. For
$(\boldsymbol r,\boldsymbol j)\in[0,u]^h\times[0,u]^s$ with
integral coordinates put
\[
       X_{i,\boldsymbol r,\boldsymbol j}
        =\be^{\boldsymbol r}\bz^{\boldsymbol j}y_i,
                  \qquad 1\le i\le k .
\]
A fixed rational relation holding infinitely often would, on
collecting the coefficients of the $y_i$, contradict the hypothesis.

\smallskip\noindent\emph{The forms at infinity.}
Write $M=\sum_{\boldsymbol a,\boldsymbol c}
M_{\boldsymbol a,\boldsymbol c}\T^{\boldsymbol a}\Zb^{\boldsymbol c}$
with $M_{\boldsymbol a,\boldsymbol c}\in K^{k\times k}$, and let
$d_0$ exceed the absolute values of all exponents in this expansion.
For $(\boldsymbol r,\boldsymbol j)\in[d_0,u-d_0]^l$ take the $k$
linear forms
\begin{equation}\label{blockshift}
 \sum_{\boldsymbol a,\boldsymbol c} M_{\boldsymbol a,\boldsymbol c}
   X_{*,\boldsymbol r+\boldsymbol a,\boldsymbol j+\boldsymbol c}
   =\be^{\boldsymbol r}\bz^{\boldsymbol j} M(\be,\bz)\by ,
\end{equation}
where $*$ denotes the column of all $k$ coordinates. The interior
restriction keeps all shifts in the box.

Group the coordinates by $\boldsymbol j$ and order the blocks by
$\omega(\boldsymbol j)$. The terms of \eqref{blockshift} in the
block indexed by $\boldsymbol j$ come precisely from $M_0(\T)$.
Their projections to this block are independent. Indeed, a relation
among the projections, with coefficients grouped by the monomials
$\T^{\boldsymbol r}$, gives a polynomial row $A(\T)$ satisfying
$A(\T)M_0(\T)=0$, whence $A=0$. Complete the projections to a basis
of the dual of the block by adjoining coordinate forms. In a block
with no interior indices take all the coordinate forms. The full
system is independent by block triangularity, since every remaining
term in \eqref{blockshift} belongs to a later block.

\smallskip\noindent\emph{The product over the places.}
At each $p\in S$ take the coordinate forms. Each block gives
$k(u+1)^h$ values with the factor $\bz^{\boldsymbol j}$ at every
place, including infinity. Its contribution is
\[
      \left(|\bz^{\boldsymbol j}|
          \prod_{p\in S}|\bz^{\boldsymbol j}|_p\right)^{k(u+1)^h}=1
\]
by the product formula. For fixed $u$ the powers of $\be$ cost
$B^{o(1)}$. Each $y_i$ occurs $(u+1)^l$ times at each finite place.
At infinity all but $O(u^{l-1})$ of the forms are of type
\eqref{blockshift}. For the others we use $|\by|_\infty\le B^{O(1)}$.
The product over all places is therefore at most
\[
        B^{(u+1)^l\sum_i(a_i-b_i)+O(u^{l-1})+o(1)},
\]
where the constant in $O(u^{l-1})$ is independent of $u$.

If $\sum_i(a_i-b_i)<0$, fix $u$ large enough to make the exponent
bounded above by a negative constant. Clearing denominators on $S$
preserves the product and clearing the rest costs $B^{o(1)}$.
The resulting integer vectors have norm at most $B^{O_u(1)}$,
so \eqref{st} gives a fixed rational relation on a subsequence,
a contradiction.
\end{proof}

\subsection{The limiting subspace}

\begin{proof}[Proof of Theorem~\ref{weighted}, \textup{(1)} $\Rightarrow$ \textup{(2)}]
Fix an accumulation point of $\bx/|\bx|_\infty$ and pass to a
subsequence converging to it. Since the $L_i$ span the dual space,
\eqref{box} gives $|\bx|_\infty\le B^{C}$ for some $C$.
Choose $R$ in \eqref{split} with $cR>C+2+\max_i|a_i|$. Then
\eqref{box} still holds when we replace $\bell$ in the coefficients
of the forms by $\be+\boldsymbol\Delta(\bz)$.

Among the subspaces of $\Q(\T,\Zb)^d$ whose specializations at
$(\be,\bz)$ contain $\bx$ infinitely often, choose one, say $U$,
of least dimension $k$. Pass to the corresponding subsequence.
By the observation after \eqref{split}, specialization eventually
preserves the rank of each fixed matrix below.

Choose a polynomial basis matrix $A$ for $U$. Among all monomials
in its nonzero maximal minors, let $\Zb^{\boldsymbol c}$ have
least weight and choose a minor $\det A_J$ containing it.
Put $C=A A_J^{-1}$. By Cramer's rule its entries are signed ratios
of maximal minors to $\det A_J$. Dividing both numerator and
denominator by $\Zb^{\boldsymbol c}$ leaves only nonnegative
weights and a denominator with nonzero constant term. The ratios
of constant terms form a matrix $C_0(\T)$ whose rows indexed by
$J$ still form the identity. Hence
\[
  C(\be,\bz)\longrightarrow C_0(\bell),\qquad
  W=\im_{\E} C_0(\bell),\qquad \dim W=k .
\]

Write $\bx=C(\be,\bz)\by$, where $\by$ consists of the entries of
$\bx$ indexed by $J$. Since $\by/|\bx|_\infty$ is bounded, the
chosen accumulation point belongs to $W_\R$. Moreover, any nonzero
row over $\Q(\T,\Zb)$ annihilating $\by$ infinitely often would
cut out a proper subspace of $U$ with the defining property of $U$.
Thus $\by$ satisfies the independence hypothesis of Lemma~\ref{lift}.

Choose $I$ attaining $\mu_{\ba}(W)$. The square matrix with rows
$L_i(\T+\boldsymbol\Delta(\Zb))C$ for $i\in I$ has constant term
with rows $L_i(\T)C_0(\T)$. This matrix is invertible over $K(\T)$
by the choice of $I$. Clearing the denominators by a common Laurent
polynomial of nonnegative weights and nonzero constant term changes
the bounds by at most a fixed factor. Since $\by$ is integral, we
may apply Lemma~\ref{lift} with $b_i=0$. We obtain
$\mu_{\ba}(W)=\sum_{i\in I}a_i\ge0$, as desired.
\end{proof}

\begin{proof}[Proof of \eqref{firstminimum}]
Let $\sigma=-\max_{W\ne0}\mu_{\ba}(W)/\dim W$. The maximum exists
since only finitely many index sets occur. Adding $t$ to each
weight dilates $\mathcal C(B)$ by $B^t$ and adds $t\dim W$ to
$\mu_{\ba}(W)$. Thus \textup{(2)} holds for the shifted weights
exactly when $t\ge\sigma$. At $t=\sigma$ the construction above
gives $\lambda_1(B_j)\le B_j^{\sigma+o(1)}$ for all large $j$.
For $t<\sigma$, necessity excludes $\lambda_1(B)\le B^t$ along
any unbounded sequence. This proves both equalities.
\end{proof}

\Needspace{10\baselineskip}
\section{Polynomial and algebraic approximation}\label{wsec}

We extend Theorem~\ref{answer} to transcendental $\theta\in\F$
of degree $m\ge2$ over $\E$. In degree $m$ the limiting direction
in Theorem~\ref{weighted} gives real algebraic approximants of
degree $m$ at every sufficiently large scale.

\subsection{Approximation in prescribed degree}
Define $w_{=n}^*$ and $w_{=n}$ by restricting $w_n^*$ to approximants
of degree $n$ and $w_n$ to irreducible polynomials of degree $n$,
respectively. A hat denotes the uniform exponent. For simultaneous
approximation, let $\lambda_n(\theta)$ be the supremum of the real
$\lambda$ for which
\[
   1\le q\le X,\qquad
   \max_{1\le i\le n}\dist{q\theta^i}\le X^{-\lambda}
\]
has an integer solution for arbitrarily large $X$. Here $\dist{u}$
is the distance to the nearest integer.

\begin{theorem}\label{fieldmain}
Suppose $\theta\in\F\setminus\A$ and $m=[\E(\theta):\E]\ge2$.
Then \eqref{mainw} and \eqref{mainu} hold with $\theta$ in place
of $\xi$. For every $n\ge1$ we also have
\begin{align}
  \lambda_n(\theta)&=\frac1{\min(n,m-1)},\qquad
             \wh\lambda_n(\theta)=\frac1n,\label{lams}\\
  \wh w_{=n}(\theta)&=\wh w_{=n}^*(\theta)=
   \begin{cases}n&n\le m,\\m-1&n>m.\end{cases}\label{exactdegrees}
\end{align}
Let $G\in\E[Y]$ be the monic minimal polynomial of $\theta$ over
$\E$. For each $\eps>0$, as $H(P)\to\infty$ through integral
polynomials of degree at most $m$ satisfying
\begin{equation}\label{supergood}
                   0<|P(\theta)|\le H(P)^{-m-\eps},
\end{equation}
the projective classes of their coefficient vectors converge to
$[G]$ in $\mathbb P^m(\R)$. In particular,
$|P'(\theta)|\gg_{\theta,\eps} H(P)$.
\end{theorem}

For $v_j=j!$ and $\theta=\alpha+L$ we have $G=f_\alpha(Y-L)$.
For instance, $\sqrt[3]{2}+L$ has $\wh w_4=4$, $\wh w_4^*=3$ and
$\wh w_{=4}^*=2$. Formula \eqref{lams} gives examples for Bugeaud's
question \cite[Problem 2.9.17]{Survey} on the spectrum of exponents
of $U_m$-numbers.

\subsection{The first infinite exponent}
Write $\theta=F(\bell)$ as in Lemma~\ref{algind}. Reduce the fraction
$F$, normalize a nonzero denominator coefficient to $1$, and let $K$
be the field generated over $\Q$ by its coefficients. Distinct
embeddings of $K$ give distinct rational functions by uniqueness,
hence distinct values at $\bell$ by Lemma~\ref{algind}. Each embedding
extends to $K\E$ fixing $\E$ by pure transcendence. Thus $m=[K:\Q]$.
In particular, $[\E(\alpha+L):\E]=[\Q(\alpha):\Q]$ for $v_j=j!$.

The $m$ images of $\beta_j=F(\bell_j)$ tend to distinct limits,
so $\deg\beta_j=m$ for all large $j$.
Clearing denominators in the product over the $m$ embeddings
and using \eqref{tail} gives
\begin{equation}\label{good}
 H(\beta_j)\le\exp(O(v_j)),\qquad
             0<|\theta-\beta_j|\ll\exp(-c v_{j+1}).
\end{equation}
As $\theta$ is transcendental, finiteness at bounded degree and height
gives $H(\beta_j)\to\infty$. Thus $v_{j+1}/v_j\to\infty$ implies
$w_{=m}^*=\infty$, and the mean value theorem applied to the minimal
polynomials gives $w_{=m}=\infty$.

Suppose $n\le m$ and $|P(\theta)|\le H(P)^{-n-\eps}$ for integral
polynomials of degree at most $n$ and unbounded height.
Apply Theorem~\ref{weighted} with $B=H(P)$, weights $1$ on the
coefficients and $-n-\eps$ on evaluation at $\theta$. On any
subspace where evaluation is nonzero, adjoining at most $n$
coordinate forms gives a dual basis of negative weight. Hence
the resulting nonzero $\E$-subspace lies in the evaluation kernel.

Over $\E$ this kernel is trivial for $n<m$, giving $w_n=n$ by
Dirichlet's theorem. For $n=m$ it is the line spanned by $G$, so
Theorem~\ref{weighted} gives the asserted projective convergence.
Separability gives $G'(\theta)\ne0$, hence the derivative bound.
Ordinary transference and Schleischitz \cite[Theorem 3.3]{Schl}
give the formula for $\lambda_n$ in \eqref{lams}.

\subsection{Uniform polynomial exponents and multiplicities}
Bugeaud and Schleischitz \cite[Corollary 2.5]{BS} proved
$\wh w_m=m$ and $\wh w_n^*\le m$ for every $U_m$-number.
For bounds on $\wh w_n$ when $n>m$, see \cite[Corollary 2.3]{Schld}.
For an integer $r\ge1$, let $\wh w_n^{(r)}$ be the uniform polynomial
exponent with each nonconstant irreducible factor of multiplicity
at most $r$. For $r=1$ these are separable polynomials
\cite[discussion of (21)]{Wir}.

\begin{proposition}\label{cap}
Let $m\ge2$. If a transcendental real $\theta$ satisfies $w_i=i$ for $1\le i<m$
and $w_m=\infty$, then
\begin{equation}\label{capformula}
       \wh w_n^{(r)}(\theta)=\min\{n,(r+1)m-1\}.
\end{equation}
In particular $\wh w_n=n$ and $\wh\lambda_n=1/n$ for all $n$.
\end{proposition}
\begin{proof}
For bounded degrees, compactness of the normalized coefficient
vectors gives $H(AB)\asymp H(A)H(B)$. Thus if all irreducible
factors of a nonzero integral polynomial of height $H$ have degree at most
$k<m$, its absolute value at $\theta$ is $\gg_\delta H^{-k-\delta}$
for every $\delta>0$, by the hypotheses on $w_i$.

Since $w_m=\infty$, we can therefore choose primitive irreducible
polynomials $Q$ of degree $m$ with $H(Q)\to\infty$ and
$-\log|Q(\theta)|/\log H(Q)\to\infty$. Fix $\eps>0$ and put
\[
             X=|Q(\theta)|^{-1/(m+\eps)},\qquad H(Q)=X^{o(1)} .
\]
Write any admissible $P$ of height at most $X$ as $Q^aR$, with
$Q\nmid R$. Then $a\le r$ and $H(R)\ll X$. If $l=\deg R>0$,
the resultant is a nonzero integer. Translating $Q,R$ by $\theta$
and expanding the Sylvester determinant along the column of
constant coefficients gives
\[
 1\ll H(Q)^l H(R)^{m-1}|R(\theta)|
       +H(Q)^{l-1}H(R)^m|Q(\theta)|.
\]
The second term is $O(X^{-\eps+o(1)})$. Hence
$|R(\theta)|\ge X^{1-m-o(1)}$. Using also $w_l=l$ for $l<m$,
we obtain, including the case of constant $R$,
\[
       |P(\theta)|\ge X^{-a(m+\eps)-\min(m-1,n-ma)-o(1)} .
\]
Since $am+\min(m-1,n-ma)\le\min(n,(r+1)m-1)$, letting $\eps\to0$
proves the upper bound.

For the lower bound, monotonicity reduces the problem to
$n<(r+1)m$. We induct on $n$. For each large $X$, Dirichlet's
theorem gives a nonzero integral $P$ of degree at most $n$ with
$H(P)\le X$ and $|P(\theta)|\ll X^{-n}$. For $n<m$ the product
estimate with $k=n-1$ forces $P$ to have degree $n$ and be
irreducible up to content.

For $n\ge m$, write $P=AB$ with $A$ the product of all irreducible
factors of degree at least $m$, counted with multiplicity.
The product estimate with $k=m-1$ gives $\deg A\ge m$. Since
$n<(r+1)m$, only factors of degree below $m$ can violate the
multiplicity bound.

If $l=\deg B>0$, induction gives an admissible $C$ of degree at most
$l$ with $H(C)\le H(B)$ and $|C(\theta)|\ll_\delta H(B)^{-l+\delta}$,
enlarging the constant for bounded $H(B)$. All factors of $B$ have
degree at most $\min(l,m-1)$, so $|B(\theta)|\gg_\delta H(B)^{-l-\delta}$.
Thus $H(AC)\ll X$ and $|A(\theta)C(\theta)|\ll_\delta X^{-n+2\delta}$.
Any common factor of $A,C$ has degree at least $m$, so $AC$ is
admissible. For $l=0$ take $A$ alone. Rescaling $X$ by a constant
and letting $\delta\to0$ proves \eqref{capformula}.

Taking $r=n$ gives $\wh w_n=n$. Suppose that $\wh\lambda_n>1/n$
and choose $1/n<\gamma<\lambda<\wh\lambda_n$. Put $H=X^\gamma$.
The vectors $(H^n P(\theta),a_1/H,\ldots,a_n/H)$, with
$P(Y)=\sum_{i=0}^n a_iY^i\in\Z[Y]$, form a unimodular lattice.
For all large $X$, simultaneous approximation gives a nonzero
vector $(q/H^n,H(p_i-q\theta^i)_{i=1}^n)$ in its dual of norm
$O(X^{-\delta})$, with $\delta=\min(n\gamma-1,\lambda-\gamma)>0$.
Among any $n+1$ independent lattice vectors, one pairs with this
dual vector to give a nonzero integer. Thus the last successive
minimum is $\gg X^\delta$ and, by Minkowski's second theorem, the
first is $O(X^{-\delta/n})$, contradicting $\wh w_n=n$.
Dirichlet's theorem gives the reverse inequality.
\end{proof}

\subsection{The critical degree}
The inequalities of Davenport, Schmidt, Bugeaud and Teuli\'e, in
the formulation of Schleischitz \cite[Theorem 3.9, (37)]{Pres}, give
\begin{equation}\label{pres}
 w^*_{=n}\ge1/\wh\lambda_n,\qquad
                  \wh w^*_{=n}\ge1/\lambda_n .
\end{equation}
By \eqref{lams}, the second inequality gives the required lower
bound in \eqref{exactdegrees} except at $n=m$, where it yields
$m-1$. The derivative bound in Theorem~\ref{fieldmain} gives
the remaining unit.

\Needspace{5\baselineskip}
\begin{proposition}\label{crit}
For $\theta$ as in Theorem~\ref{fieldmain} we have
$\wh w_{=m}^*(\theta)=m$.
\end{proposition}
\begin{proof}
Fix $0<\delta<1/4$ and consider the unimodular lattice
\[
      \mathcal D_X=\{(X^m P(\theta),a_1/X,\ldots,a_m/X):
          P(Y)=\textstyle\sum_{i=0}^m a_iY^i\in\Z[Y]\}.
\]
Let $\lambda_1\le\cdots\le\lambda_{m+1}$ be its successive minima
with respect to the unit cube.

If $\lambda_1\le X^{-\delta}$, we obtain a nonzero $P$ with
$H(P)\ll X^{1-\delta}$ and $|P(\theta)|\le X^{-m-\delta}$.
Then $H(P)\to\infty$ by transcendence, and \eqref{supergood}
holds for some fixed $\eps>0$. Hence $|P'(\theta)|\gg H(P)$.
By the product estimate in the proof of Proposition~\ref{cap}, $P$ has degree
$m$ and is irreducible up to content. Taylor's formula gives a
real root $\beta$ of degree $m$ with
\[
 H(\beta)\le H(P),\qquad H(\beta)|\theta-\beta|\ll X^{-m-\delta}.
\]
Indeed, at distance $2|P(\theta)/P'(\theta)|$ on either side of
$\theta$, the linear term dominates the constant term and remainder
together, giving opposite signs.

If $\lambda_1>X^{-\delta}$, Minkowski's second theorem gives
$\lambda_{m+1}\ll X^{m\delta}$. Rounding in a real basis of
$m+1$ short vectors of $4\mathcal D_X$ shows that every translate
of this lattice comes within $O(X^{m\delta})$ of any given point.
Use the translate for $P\equiv Y^m+2\pmod4$ and the point
$(0,X^{2m\delta},0,\ldots,0)$ corresponding to
$X^{1+2m\delta}(Y-\theta)$. The congruence makes $P$ Eisenstein
at $2$, and the approximation gives
\[
 |P(\theta)|\ll X^{-m+m\delta},\qquad
   H(P)\ll X^{1+2m\delta},\qquad
   P'(\theta)=X^{1+2m\delta}+O(X^{1+m\delta}).
\]
The same Taylor argument yields a real root $\beta$ of degree $m$
with $H(\beta)|\theta-\beta|\ll X^{-m+m\delta}$.
In either case the height is at most $C X^{1+2m\delta}$ for a
fixed $C$. Letting $\delta\to0$ gives $\wh w_{=m}^*\ge m$.
The mean value theorem gives $\wh w_{=m}^*\le\wh w_m=m$.
\end{proof}

\begin{proof}[Completion of the proofs of Theorems~\ref{answer} and~\ref{fieldmain}]
Applying the mean value theorem to minimal polynomials gives
$w_{=n}^*\le w_{=n}$ and $\wh w_{=n}^*\le\wh w_{=n}$.
For $n<m$, \eqref{pres} and \eqref{lams} give both lower bounds
$n$, matching $w_n=n$. For $n=m$, Proposition~\ref{crit} and
$\wh w_m=m$ give \eqref{exactdegrees}. For $n>m$, \eqref{pres}
gives $\wh w_{=n}^*\ge m-1$. Every irreducible polynomial of degree
$n$ is coprime to $Q$ in the proof of Proposition~\ref{cap}, so
the resultant estimate there with $a=0$ gives $\wh w_{=n}\le m-1$.

For $n\ge m$, monotonicity and Proposition~\ref{crit} give
$\wh w_n^*\ge m$, with the reverse inequality by
\cite[Corollary 2.5]{BS}. This proves Theorem~\ref{fieldmain}.
Taking $v_j=j!$ and $\theta=\alpha+L$ gives Theorem~\ref{answer}.
\end{proof}

\section{The factors of exceptionally small polynomials}\label{rigidsec}

For a rational function of a single lacunary series, we can identify
a factor of each exceptionally small polynomial even above degree
$m$. It comes from one of two consecutive truncations.

\subsection{Rational functions of a lacunary series}
For an integer $a\ge2$ put
\[
       t=\sum_{j\ge1}a^{-v_j},\qquad e_j=\sum_{i\le j}a^{-v_i}.
\]
Let $F\in\A(T)$ be nonconstant, put $\theta=F(t)$ and suppose that
$m=[\Q(T,F):\Q(T)]\ge2$. Choose an irreducible equation
$G(T,Y)\in\Z[T,Y]$ for $F$, primitive over $\Q[T]$.
The argument with conjugates in Section~\ref{wsec} shows that
$G(e_j,Y)$ is proportional to the minimal polynomial of $F(e_j)$
for all sufficiently large $j$.

\begin{theorem}\label{factors}
Fix $n\ge m$ and $\eps>0$. For a nonzero integral $P$ of degree at
most $n$ put $B=H(P)$ and let $j$ be maximal with
$v_j\le(n+3+\eps)\log_a B$. For all sufficiently large $B$,
\[
 |P(\theta)|\le B^{-n-\eps}\quad\Longrightarrow\quad
 G(e_{j-1},Y)\mid P(Y)\quad\text{or}\quad G(e_j,Y)\mid P(Y)
 \quad\text{in }\Q[Y].
\]
Consequently, for every $n\ge1$,
\begin{equation}\label{ordinaryexact}
 w_{=n}(\theta)=w_{=n}^*(\theta)=
 \begin{cases} n & n\ne m,\\ \infty & n=m.\end{cases}
\end{equation}
\end{theorem}

The divisibility assertion applies even to reducible $P$.
For rational and algebraic functions at Liouville numbers see
\cite[Corollary 1]{CMT}, \cite[Theorem 3.1 and Corollary 3.3]{BM}
and \cite{Mar}.

For a translate $F(T)=\alpha+T$, the estimate
$\deg_Z P_0(Z,\alpha+E+Z)\le \deg_Z P_0+\deg_Y P_0$ suffices.
For general $F$ we need a bound on the order of vanishing
independent of $\deg F$.

\begin{lemma}\label{contact}
Let $E,T$ be independent indeterminates. Suppose
$A\in\Q(E)[T,Y]$ has bidegree at most $(b,n)$ with $b\ge1$,
and $A(T,F(T))\ne0$. Then
\[
          \operatorname{ord}_{T=E} A(T,F(T))\le b(n+1).
\]
\end{lemma}
\begin{proof}
For each irreducible factor $R$ of $A$ over $\Q(E)$, let $(u,k)$
be its bidegree and $l$ the order of $R(T,F(T))$ at $T=E$. If $u=0$,
then $l\le k$ since $F'(E)\ne0$. If $k=0$ and $l>0$, then $R$ is
proportional to $T-E$, so $u=l=1$.

Suppose $u,k,l>0$. Normalize a nonzero coefficient of $R$ to $1$
and differentiate in $E$ with $T,Y$ fixed. If $R_E=0$, then
$R(T,F(T))$ is a nonzero rational function over $\A$ and cannot
vanish at the indeterminate $E$. Thus $R_E\ne0$. Normalization
and irreducibility give $\gcd(R,R_E)=1$.

For each conjugate $F^\sigma$, the order of $R(T,F^\sigma(T))$
at $T=E$ is $l$, so that of $R_E(T,F^\sigma(T))$ is at least
$l-1$ by differentiation in $E$ at fixed $T$. By irreducibility
$R(E,Y)\ne0$, and the $m$ distinct roots $F^\sigma(E)$ give $k\ge m$.

In the target of the Sylvester map for $R,R_E$ in $Y$, replace
the coefficients of $Y^0,\ldots,Y^{m-1}$ by evaluations at the
$F^\sigma(T)$. Over the extended constant field the determinant
at $T=E$ is a nonzero Vandermonde determinant, so the change is
invertible over the power series ring in $T-E$. Each evaluation
row is divisible by $(T-E)^{l-1}$. Hence
\[
       m(l-1)\le \deg_T\operatorname{Res}_Y(R,R_E)\le 2uk .
\]
Since $m\ge2$, each factor with $u>0$ contributes at most $uk+1$.
Counting multiplicities, there are at most $b$ such factors.
The total order is therefore at most $b+b\sum k\le b(n+1)$.
\end{proof}

\subsection{From the coefficient space to a truncation factor}
\begin{proof}[Proof of Theorem~\ref{factors}]
Suppose that the implication fails along a sequence $B\to\infty$.
Put $e=e_{j-1}$, $D=a^{v_j}$ and $z=D^{-1}$. After passing to a
subsequence we may assume $\log_B D\to\tau$. By the choice of $j$,
\[
 H(e)=B^{o(1)},\qquad t=e+z+O(B^{-n-3-\eps}).
\]
Since the first factor is absent, $P(F(e))\ne0$. An integer of
size $B^{o(1)}$ clears its algebraic denominators and its other
conjugates are $O(B)$. Taking norms in the coefficient field of
$F$ gives $|P(F(e))|\ge B^{1-m-o(1)}$. As
$|P(F(e))|\ll B^{-n-\eps}+B/D$ and $n\ge m$, we have $\tau\le m$.

Let $\bx$ be the coefficient vector of $P$ padded to length $n+1$.
As in Theorem~\ref{weighted}, choose $U\subset\Q(E,Z)^{n+1}$
of least dimension $h$ whose specialization at $(e,z)$ contains
$\bx$ along a subsequence. This works even for $\tau=0$ since
$z\to0$ and $e$ tends to the transcendental number $t$. Thus the
coefficient of the lowest power of $Z$ in any nonzero polynomial
has nonzero limit.

\subsubsection*{A polynomial basis}
Let $C$ be a basis matrix for the saturated module
$U\cap\Q(E)[Z]^{n+1}$ over $\Q(E)[Z]$, minimizing the sum of
the column degrees $d_1,\ldots,d_h$. The quotient is torsion free
over a principal ideal domain, so the module is a direct summand
and $C$ has a polynomial left inverse.

The leading column coefficients are independent. A dependence
would allow us to lower the degree of a column of maximal degree
in that relation by subtracting polynomial multiples of the others.
Hence the matrix $C^*$ with columns $C_i^*(Z)=Z^{d_i}C_i(1/Z)$
has full rank at $0$, and also away from $0$ by the left inverse
of $C$. Its maximal minors thus generate the unit ideal, giving
a polynomial left inverse by B\'ezout's identity.

Write $\bx=C(e,z)\by$. By minimality of $U$, no nonzero row over
$\Q(E,Z)$ annihilates $\by$ at $(e,z)$ infinitely often. Thus
$y_i\ne0$ eventually, and the left inverse of $C$ gives $|y_i|\ll B$.
Since $\bx=C^*(e,D)(D^{-d_i}y_i)_i$ and $D$ is integral, the left
inverse of $C^*$ expresses the $D^{-d_i}y_i$ with a common denominator
of size $B^{o(1)}$ coming from its coefficients at $e$. Hence
$D^{d_i}B^{-o(1)}\le |y_i|$, and taking also the product at
$p\mid a$ gives
\begin{equation}\label{finitegain}
  \tau d_i\le1,\qquad
  \prod_{p\mid a}|y_i|_p\le B^{-\tau d_i+o(1)} .
\end{equation}

\subsubsection*{The competing degree bounds}
Identify $C_i$ with a polynomial $P_i(Z,Y)$ of degree at most $n$
in $Y$ and put $R_i(Z)=P_i(Z,F(E+Z))$. Some $R_i$ is nonzero,
since otherwise $P(F(e+z))=0$ and the second factor divides $P$.
For $l=\min_i\operatorname{ord}_{Z=0}R_i$ and $\delta=\sum_i d_i$,
we claim
\begin{equation}\label{ineqfactor}
                 n+\eps\le h-1+\tau(l-\delta).
\end{equation}
The proof of Lemma~\ref{lift} applies with a single variable
$z=a^{-v_j}$ and $S=\{p:p\mid a\}$, since powers of $z$ have
distinct weights and $|z|\prod_{p\mid a}|z|_p=1$.
Clear denominators in $Z^{-l}(R_i)_i$ by a polynomial nonzero
at $Z=0$. The resulting row is nonzero there, so $h-1$ coordinate
forms complete it to a basis at $Z=0$. Since
$P(F(e+z))=O(B^{-n-\eps})$, the first form on $\by$ is
$O(B^{-n-\eps}D^l)$ and the others are $O(B)$. The finite places
contribute $\tau\delta$ by \eqref{finitegain}. The lemma gives
$-n-\eps+\tau l+h-1\ge\tau\delta$, proving \eqref{ineqfactor}.

We show that $\tau(l-\delta)\le n+1-h$, contradicting
\eqref{ineqfactor}. Suppose first that $h_0>0$ columns have
degree zero in $Z$. Since $F'(E)\ne0$, each corresponding
polynomial in $Y$ vanishes at $F(E)$ to order at least $l$ and is
therefore divisible by $G(E,Y)^l$ over $\Q(E)$. The space of such
multiples of degree at most $n$ has dimension $n+1-ml$, so
$ml\le n+1-h_0$. As $\delta\ge h-h_0$, this gives
$m(l-\delta)\le n+1-h$. The desired bound follows from
$0\le\tau\le m$.

It remains to consider $b=\min_i d_i\ge1$. By \eqref{finitegain},
$\tau b\le1$, so it suffices to show $l-\delta\le b(n+1-h)$.
Choose $i$ with $d_i=b$. If $R_i\ne0$, Lemma~\ref{contact} with
$T=E+Z$ gives $l\le b(n+1)$, and $\delta\ge bh$ gives the claim.
If $R_i=0$, then $b\ge\deg F$, where $\deg F$ is the larger of
the degrees of the reduced numerator and denominator. Indeed, over
the algebraic coefficient field the polynomial $P_i$ is divisible
by the primitive linear equation of $F(E+Z)$ in $Y$. Choose $j$
with $R_j\ne0$. Clearing the denominator of $F$ gives
$l\le d_j+n\deg F$, while $\delta\ge d_j+(h-1)b$. This proves
the claim in the remaining case. For a translate, the simpler
bounds $l\le d_j+n$ and $\delta\ge d_j+h-1$ suffice.

For $n>m$ neither factor divides an irreducible polynomial of
degree $n$, so $w_{=n}\le n$. Conversely, \eqref{pres} gives
$w_{=n}^*\ge1/\wh\lambda_n=n$. Section~\ref{wsec} gives
\eqref{ordinaryexact} for $n\le m$.
\end{proof}

For $F(T)=\alpha+T$, $a=10$ and $v_j=j!$, the possible factors are
$f_\alpha(Y-L_{j-1})$ and $f_\alpha(Y-L_j)$. Below degree $m$,
Theorem~\ref{answer} rules out such small values at large heights.
For $\xi=\sqrt[3]{2}+L$, we have $w_4=\infty$ and $w_{=4}=4$.
Every quartic of sufficiently large height $H$ with
$|P(\xi)|\le H^{-4-\eps}$ has a cubic truncation factor.

\subsection{Several series in the same base}
\begin{corollary}\label{samebase}
The divisibility assertion of Theorem~\ref{factors} holds for
$\theta=F(\bell)$ as in Theorem~\ref{fieldmain} if all entries
of $\bell$ have the same integer base $a$. The two possible factors
are the minimal polynomials of $F(\bell_{j-1})$ and $F(\bell_j)$.
In particular, \eqref{ordinaryexact} holds for all such $\theta$.
\end{corollary}
\begin{proof}
Along a subsequence of counterexamples fix the coefficient vector
$\boldsymbol c$ at index $j$, so the increment is $\boldsymbol c Z$
with $Z=a^{-v_j}$. If $F(\T+\boldsymbol c Z)=F(\T)$ identically,
the tail estimate gives $|P(F(\bell_{j-1}))|\ll B^{-n-\eps}$,
contradicting the norm bound. Otherwise an invertible rational
linear change takes $\boldsymbol c$ to the first coordinate vector.
In the new variables $(T,\boldsymbol U)$ the consecutive truncations
are $(e,\boldsymbol u)$ and $(e+Z,\boldsymbol u)$.

The polynomial basis argument and Lemma~\ref{contact} apply over
$\Q(\boldsymbol U)$, holding $\boldsymbol U$ fixed in differentiation.
Indeed, the transformed $F$ is nonconstant in $T$ and retains $m$
distinct conjugates over $\Q(\boldsymbol U,T)$. By Lemma~\ref{algind},
each fixed nonzero rational function of $(E,\boldsymbol U)$ over
the coefficient field has nonzero limit at $(e,\boldsymbol u)$.
Its coordinates in a fixed number field basis have height $B^{o(1)}$.
Lemma~\ref{lift} allows these extra variables. By the left inverse
of $C^*$ the finitely many extra primes from the change of variables
cost at most $B^{o(1)}$ in \eqref{finitegain}.
\end{proof}

\Needspace{10\baselineskip}
\section{Simultaneous and multiplicative approximation of matrices}\label{matsec}

Weighting the rows separately expresses both multiplicative
exponents in terms of intersections with graphs of submatrices.

\subsection{Two multiplicative exponents}
Let $A\in\F^{s\times r}$, where $s,r\ge1$. Denote by
$\omega_\infty(A)$ and $\omega^\times(A)$ the suprema of the real
numbers $w$ for which the respective inequalities
\begin{equation}\label{mprod}
 \prod_{i=1}^s\dist{(A\bq)_i}\le |\bq|_\infty^{-w},
 \qquad
 \prod_{i=1}^s\dist{(A\bq)_i}\le
           \left(\prod_{j=1}^r\max(1,|q_j|)\right)^{-w}
\end{equation}
hold for infinitely many nonzero $\bq\in\Z^r$.

Write $[r]=\{1,\ldots,r\}$ and let $\Gamma_M=\{(x,Mx)\}$ denote
the real graph of a matrix $M$. For nonempty sets $I\subseteq[s]$
and $J\subseteq[r]$, write $A_{I,J}$ for the submatrix with rows
in $I$ and columns in $J$. For a nonzero $\E$-subspace
$W\subseteq\E^{|J|+|I|}$ put
\[
 t(W)=\dim(W_\R\cap\Gamma_{A_{I,J}}),\qquad
 \rho(W)=\dim W-t(W).
\]
Thus $\rho(W)$ is the rank of the error map
$(x,y)\mapsto A_{I,J}x-y$ on $W_\R$. In the maxima below we omit
terms with $t(W)=0$ and interpret a positive numerator divided by
zero as infinity.

\begin{theorem}\label{mformula}
For each $A$ as above,
\begin{equation}\label{omegas}
 \omega_\infty(A)=\max_{I,W\ (J=[r])}\frac{|I|t(W)}{\rho(W)},
 \qquad
 \omega^\times(A)=\max_{I,J,W}\frac{|I|t(W)}{|J|\rho(W)} .
\end{equation}
\end{theorem}

The pencil formula of Breuillard and de Saxc\'e \cite[Theorem 13]{BdS}
uses rational subspaces and holds almost everywhere on analytic
manifolds with Zariski closure defined over $\overline{\Q}$,
including single algebraic matrices. In \eqref{omegas} the
subspaces are defined over $\E$. For $v_j=j!$ the graph of $(L)$
is itself an $\E$-line, giving an infinite exponent although it
contains no nonzero rational point.

\begin{proof}
\emph{Lower bounds.}
Fix $I,J,W$ contributing to one of the maxima. Give the input
coordinates weight $1$ and the error forms $(A_{I,J}x-y)_i$
weight $-u$, where $u>0$. A basis of minimum weight contains
$\rho(W)$ error forms, and its weight is $t(W)-u\rho(W)$.
For $u<t(W)/\rho(W)$, Theorem~\ref{weighted} gives integer vectors
$\bq,\bp$, not both zero, with
\[
   |\bq|_\infty\le B^{1+o(1)},\qquad
   |(A_{I,J}\bq-\bp)_i|\le B^{-u+o(1)}
\]
along some sequence $B\to\infty$. Eventually $\bq\ne0$, since
otherwise $\bp=0$. Extend $\bq$ by zeros outside $J$. A bounded
subsequence would give a fixed nonzero input with zero error on
$I$, hence infinite exponents by taking multiples. Otherwise the
error product is at most $B^{-|I|u+o(1)}$ and the input heights
are at most $B^{1+o(1)}$ and $B^{|J|+o(1)}$, respectively.
Take $J=[r]$ for the first bound and let $u$ tend to $t(W)/\rho(W)$.

\smallskip\noindent\emph{Upper bounds.}
Suppose the relevant maximum $\Omega$ is finite. A nonzero
integral input with zero error in one row would give a rational
line in its graph, forcing $\Omega=\infty$.

Suppose the corresponding inequality in \eqref{mprod} holds
infinitely often for some $w>\Omega$. Denote the input height by
$B$ and choose $p_i$ nearest to $(A\bq)_i$.
On a subsequence we have
\[
 |q_j|\le B^{b_j+o(1)},\qquad
 |(A\bq-\bp)_i|\le B^{-a_i+o(1)},\qquad
        a_i\ge0,\qquad \sum_i a_i>\Omega .
\]
Indeed, take $a_i$ to be the limit of
$\min\{w+1,-\log_B\dist{(A\bq)_i}\}$. The sum of these limits
is at least $w$. For the first height put $b_j=1$ for all $j$.
For the second put $b_j=\lim\log_B\max(1,|q_j|)$, so that
$\sum_j b_j=1$.

Theorem~\ref{weighted} with weights $-a_i,b_j$ gives an
$\E$-subspace $V$ of nonnegative minimum weight whose real span
contains a limiting direction of $(\bq,\bp)$. Put
\[
 D=\{x:(x,Ax)\in V_\R\},\qquad
 G=\{Ax-y:(x,y)\in V_\R\}.
\]
The errors are bounded, $|\bq|_\infty\to\infty$ and
$|\bp|_\infty\ll_A|\bq|_\infty$, so this direction lies in the
graph with nonzero input. Hence $D\ne0$.

Let $\pi_I$ denote projection onto the coordinates in $I$, and
$E_J$ the input coordinate subspace supported on $J$. For $z\ge0$
put $I_z=\{i:a_i>z\}$ and $J_z=\{j:b_j>z\}$. The minimum weight
of a basis on $V_\R$ is
\begin{equation}\label{greedy}
 \int_0^\infty\dim(D\cap E_{J_z})\,dz
                -\int_0^\infty\dim\pi_{I_z}G\,dz .
\end{equation}
Indeed, the greedy basis contains $\dim\pi_{I_z}G$ forms of
weight below $-z$. The number above $z$ is the dimension of the
common kernel of all forms of weight at most $z$, namely
$\dim(D\cap E_{J_z})$. Integrating gives \eqref{greedy}.

Set $\kappa=\min_{I\ne\varnothing}\dim\pi_I G/|I|$.
If $\kappa=0$, projection onto the inputs and one of the
corresponding output coordinates gives a nonzero $\E$-subspace
in the graph of that row, contrary to $\Omega<\infty$.
Fix $I$ attaining the minimum. For a nonempty $J$, impose
$x\in E_J$ on $V_\R$ and project onto $(x_J,y_I)$. The resulting
space is defined over $\E$, its intersection with the graph has
dimension at least $\dim(D\cap E_J)$, and its error rank is at most
$\dim\pi_I G$. The definition of $\Omega$ therefore gives
\[
 \dim D\le\kappa\Omega\quad\text{in the first case},\qquad
 \dim(D\cap E_J)\le |J|\kappa\Omega\quad\text{in the second}.
\]
Thus the first integral in \eqref{greedy} is at most $\kappa\Omega$,
since $J_z=[r]$ precisely for $0\le z<1$ in the first case and
$\int_0^\infty|J_z|\,dz=1$ in the second. The second integral
is at least $\kappa\int_0^\infty |I_z|\,dz=\kappa\sum_i a_i$,
contradicting nonnegativity.
\end{proof}

\subsection{One column and rational functions of a translate}
When $A=(x_1,\ldots,x_s)^{\mathsf T}$, put
$d(I)=\dim_\E\Span_\E\{1,x_i:i\in I\}$. The least dimension of an
$\E$-subspace whose real span contains the graph line for $I$
is $d(I)$. Indeed, the $\E$-linear relations on the coordinates
of $(1,(x_i)_{i\in I})$ cut out a space of precisely this dimension.
Consequently \eqref{omegas} reduces to
\begin{equation}\label{onecol}
       \omega_\infty(A)=\omega^\times(A)=
           \max_{\varnothing\ne I\subseteq[s]}\frac{|I|}{d(I)-1}.
\end{equation}

\begin{corollary}\label{arbitrary}
Suppose $\xi=\alpha+L$ as in Theorem~\ref{answer}, and
$1,R_1,\ldots,R_s\in\Q(Y)$ are linearly independent over $\Q$.
For $x_i=R_i(\xi)$ and $v_j=j!$ one has
\[
        d(I)=\min(m,|I|+1),\qquad
        \omega^\times(A)=\max\left(1,\frac{s}{m-1}\right).
\]
More precisely, for $y_i\ge0$, arbitrarily large integers $q$
can satisfy $\dist{qx_i}\le q^{-y_i+o(1)}$ for all $i$ if and only if
the sum of the largest $\min(s,m-1)$ of the $y_i$ is at most one.
\end{corollary}
\begin{proof}
Choose $k\le\min(s,m-1)$ of the $R_i$. Clearing a common denominator
in these functions and $1$ gives linearly independent polynomials
$P_0,\ldots,P_k\in\Q[Y]$. By column operations over $\Q$ we may
assume that their degrees satisfy $h_0<\cdots<h_k$.
For distinct conjugates $\alpha_0,\ldots,\alpha_k$ of $\alpha$,
the coefficient of $T^{\sum h_i-k(k+1)/2}$ in
$\det(P_i(T+\alpha_j))_{j,i=0}^k$ is
\[
  \left(\prod_i\operatorname{lc}(P_i)\right)
       \det(\alpha_j^u)_{j,u=0}^k
       \det\left(\binom{h_i}{u}\right)_{u,i=0}^k\ne0 .
\]
Indeed, a nonzero contribution to the determinant requires distinct
powers of the $\alpha_j$, whose least possible sum is $k(k+1)/2$.
Both determinants in the displayed expression are Vandermonde
determinants up to nonzero constants. Since $L$ is transcendental,
the determinant remains nonzero at $T=L$. Applying the embeddings
that fix $\E$ proves the required independence. The reverse bound
follows from $[\E(\xi):\E]=m$, and \eqref{onecol} now gives
the asserted exponent.

For necessity apply \eqref{onecol} to the $\min(s,m-1)$ largest
weights. Conversely, discard zero weights, leaving $s'>0$ rows
unless the assertion is trivial. On the smallest $\E$-subspace
whose real span contains their graph line, the dimension is
$1+\min(s',m-1)$ and the error rank is $\min(s',m-1)$. With input
weight $1$ and error weights $-y_i$, the assumed sum bound gives
nonnegative minimum weight. Theorem~\ref{weighted} yields
$|q|\le B^{1+o(1)}$ with errors at most $B^{-y_i+o(1)}$.
Eventually $q\ne0$, since otherwise every integral output vanishes.
Each $x_i$ is irrational by the formula for $d(\{i\})$, so
$|q|\to\infty$. Changing signs if necessary now gives the result.
\end{proof}

\section{Common recurrences with several inputs}\label{digitsec}

\subsection{Digit prefixes of unequal lengths}
For an integer base $b\ge2$, let $d_{i,j}$ be the $j$th fractional
digit of $x_i$, using the terminating expansion when possible.
Given prefix lengths $N_i\ge0$, define $L_b^{\rm aff}$ as the least
integer $h\ge0$ admitting real coefficients $c_i,c'_j$ with
\begin{equation}\label{rec}
 d_{i,u+h+1}=c_i+\sum_{j=0}^{h-1}c'_j d_{i,u+j+1},
             \qquad 0\le u<N_i-h,\quad 1\le i\le s,
\end{equation}
where the $c'_j$ are common to all rows. Setting all $c_i=0$
defines $L_b^{\rm lin}$. Write $N=\max_iN_i>0$ and $y_+=\max(y,0)$.

The homogeneous system has $h$ unknowns and $\sum_i(N_i-h)_+$
equations. Balancing these counts gives both orders up to $o(N)$.
We prove this by converting a large rank defect into a small
product of approximation errors as in Section~\ref{matsec}.

\begin{theorem}\label{digitintro}
Suppose $x_1,\ldots,x_s\in\F$ and $1,x_1,\ldots,x_s$ are independent
over $\E$. Then, as $N\to\infty$, uniformly in $b$ and the lengths,
\begin{equation}\label{balance}
 L_b^{\rm lin}=\Lambda+o(N),\qquad L_b^{\rm aff}=\Lambda+o(N),
 \qquad \sum_i(N_i-\Lambda)_+=\Lambda .
\end{equation}
The same conclusion holds for $l$ numbers obtained by dividing the
last $l$ entries of $M(1,x_1,\ldots,x_s)^{\mathsf T}$ by the first.
Here $1\le l\le s$ and $M$ may vary over integral matrices of full
row rank with $l+1$ rows and $\log_b\max|M_{ij}|\le f(N)$, for any
fixed $f(N)=o(N)$. In this case the lengths and the equation
defining $\Lambda$ refer to the $l$ ratios.
\end{theorem}

For equal lengths, $\Lambda=sN/(s+1)$. By Corollary~\ref{arbitrary}
we may take any $s<m$ distinct positive powers of $\xi$ from
Theorem~\ref{answer}. For $s\ge m$ and infinitely many $N$, a
nontrivial integral combination of the powers with coefficient
height $2^{o(N)}$ has $N$ initial zero digits in base two.

We treat fixed inputs first and varying ratios in
Section~\ref{projective}.

\subsection{The matrix recurrence and its order}
For a real $s\times r$ matrix $A=(\alpha_{ij})$, let $D_j$ consist
of the $j$th fractional digits of its entries in base $b$.
The affine order in direction $0\ne v\in\R^r$ is the least integer
$h\ge0$ such that
\begin{equation}\label{vec}
   (D_{u+h+1}v)_i=c_i+\sum_{a=0}^{h-1}(D_{u+a+1}v_a)_i,
             \qquad 0\le u<N_i-h ,
\end{equation}
holds in every row with $c_i\in\R$ and shared vectors $v_a\in\R^r$.
The homogeneous order requires $c_i=0$. For the full matrix,
\eqref{vec} must hold at the same order for every coordinate
vector $v$, with coefficients allowed to depend on $v$. Write
$L_b^*$ for either order and $L_b^*(v)$ for a given direction.
For $r=1$ this reduces to \eqref{rec}.

G.~Schmidt and Sidorenko \cite[preprint, Problem 2]{SS} formulated
the synthesis problem for unequal lengths over a field. For random
sequences of equal length over a finite field, the proportion
$s/(s+1)$ occurs in \cite[Theorem 28]{VC} and \cite[Theorem 1]{MV}.
See \cite[Proposition 2]{LV} for rank criteria over formal power
series, and \cite[Theorem 1]{AB} and \cite[Theorems 2.7 and 2.10]{Lin}
for long common blocks and fixed congruences in expansions of
algebraic numbers. Here the number of real coefficients grows
with the prefix lengths.

\Needspace{12\baselineskip}
\begin{theorem}\label{matrixdigits}
For $A\in\F^{s\times r}$ the following are equivalent.
\begin{enumerate}
\item $\omega_\infty(A)=r$.
\item For every nonempty set of rows $I$ and every
$\E$-subspace $W\subseteq\E^{r+|I|}$,
\begin{equation}\label{semistab}
   (r+|I|)\dim(W_\R\cap\Gamma_{A_{I,[r]}})\le r\dim W .
\end{equation}
\end{enumerate}
Under either condition, both the affine and the homogeneous orders
satisfy
\begin{equation}\label{matrixbal}
       L_b^*=\Lambda_r+o(N),\qquad
           \sum_i(N_i-\Lambda_r)_+=r\Lambda_r ,
\end{equation}
for every nonzero direction and for the full matrix, uniformly in
$b$, the lengths and the direction. For equal lengths the main term
is $sN/(r+s)$.
\end{theorem}

The equivalence follows from \eqref{omegas}, with the ambient
space giving the lower bound $r$. The proof of \eqref{matrixbal}
works for any real $A$ with $\omega_\infty(A)=r$. For certain
lengths a weaker condition suffices (Corollary~\ref{triangle}).

\subsection{Hankel rank at the critical width}
For $0\le h\le N$, let $H_h$ be the matrix with rows
\[
  \big((D_{u+1})_{i,*},\ldots,(D_{u+h})_{i,*}\big),
            \qquad 0\le u<(N_i-h)_+ .
\]
It has $R_h=\sum_i(N_i-h)_+$ rows and $rh$ columns. Put
$\rho_h=\rank H_h$. For arbitrary digit streams,
\begin{equation}\label{sandwich}
 h-(rh-\rho_h)\le L_b^{\rm lin}\le h+R_h-\rho_h,
 \qquad L_b^{\rm lin}-1\le L_b^{\rm aff}\le L_b^{\rm lin}.
\end{equation}
Indeed, translating a homogeneous recurrence of order $l<h$ gives
$h-l$ independent column relations, with last nonzero blocks in
distinct positions. For the upper bound put $t=R_h-\rho_h$ and
assume $h+t<N$. A nonzero row relation at width $h+t$ would give
$t+1$ row relations at width $h$ by restriction to consecutive
groups of $h$ blocks. These are independent since the largest
offset in any participating stream increases at each step.
This contradicts the definition of $t$. Thus $H_{h+t}$ has full
row rank and every output is attainable. Subtracting consecutive
affine equations gives a homogeneous recurrence of order one higher.

At $h=\floor{\Lambda_r}$ the dimensions of $H_h$ differ by $O(1)$,
so by \eqref{sandwich} it suffices to bound its nullity. The next
lemma converts column dependence into simultaneous approximation.

\begin{lemma}\label{filter}
Let $1\le h\le N$ and $0\le m_i\le N$ be integers. Form the matrix
with $h$ blocks of columns as above and the first $m_i$ rows in
stream $i$, continuing the digit expansions as needed.
If its columns are dependent, there is a nonzero $\bq\in\Z^r$ with
\begin{equation}\label{approx}
   |\bq|_\infty\le b^{h+O_r(w)},\qquad
         \dist{(A\bq)_i}\le b^{-m_i+O_r(w)},\qquad
              w=\left\lceil\sqrt{N(1+\log_b N)}\right\rceil .
\end{equation}
\end{lemma}
\begin{proof}
Let $S$ be the forward shift and $d_{ij}$ the digit sequence
of $\alpha_{ij}$. A column relation is an $r$-tuple of polynomials
in $S$ of degree less than $h$. To obtain small integral coefficients,
adjoin $w$ column blocks and keep the first $(m_i-w)_+$ rows of
each stream. The given relation and its first $w$ translates are
independent, so the rank is at most $p-w$, where $p=r(h+w)$.
Choose a basis among the rows. For $H=(2pb)^{\lceil p/w\rceil}$,
the vectors in $\{0,\ldots,H\}^p$ give at most
$(2pbH)^{p-w}<(H+1)^p$ lists of inner products with this basis.
Subtracting two with the same list gives a nonzero integral
polynomial tuple $(F_j)_{j=1}^r$ satisfying the relations, with
$D=\log_b\sum_j\|F_j\|_1\le\log_b(pH)=O_r(w)$ in the coefficient
sum norm.

Factor out the largest common power of $X-b$, writing
$F_j=(X-b)^l Q_j$. Then $Q_j\in\Z[X]$ and $\bq=(Q_j(b))_j\ne0$.
Since the lowest nonzero coefficient of each nonzero $F_j$
is divisible by $b^l$, we have $l\le D$. To count the surviving
relations, expand $(X-b)^{-l}=\sum_{a\ge0}\gamma_a X^a$. Then
\[
  \sum_a|\gamma_a|=(b-1)^{-l}\le1,\qquad
  \sum_{a\ge T}|\gamma_a|
    \le b^{-T/2}(b-\sqrt b)^{-l}\le b^{-T/2+2l}.
\]
This includes the constant series for $l=0$. The first bound gives
$\sum_j\|Q_j\|_1\le b^D$. Take $T=\lceil8D+10\rceil$ and apply
the series in $S$ to $\sum_j F_j(S)d_{ij}$. In the first
$(m_i-w-T)_+$ positions the terms with $a<T$ vanish, and the tail
has absolute value at most $b^{D+1-T/2+2l}<1$. Thus the integral
sequence $\sum_j Q_j(S)d_{ij}$ vanishes there. The digit expansion gives
\[
 (A\bq)_i\equiv\sum_{u\ge0}\sum_j
      (Q_j(S)d_{ij})_{u+1} b^{-u-1}\pmod{\Z}.
\]
Summing the geometric tail and using $\deg Q_j<h+w$ gives
\eqref{approx}.
\end{proof}

\begin{proof}[Proof of Theorem~\ref{matrixdigits}]
Put $h_0=\floor{\Lambda_r}$ and $m_i=(N_i-h_0)_+$.
Then $0\le R_{h_0}-rh_0<r+s$. Suppose $rh_0-\rho_{h_0}\ge\eps N$
along a sequence with $N\to\infty$. For
$h=h_0-\floor{\eps N/(2r)}$ the first $rh$ columns remain linearly
dependent. Apply Lemma~\ref{filter} with these columns and the same
$m_i$. Since $\omega_\infty(A)=r$, for $0\ne\bq\in\Z^r$ we have
\[
      \prod_i\dist{(A\bq)_i}\gg_{A,\delta}
                            |\bq|_\infty^{-r-\delta}\quad(\delta>0).
\]
No factor vanishes, since multiples of $\bq$ would then give an
infinite exponent. By \eqref{approx},
$rh_0\le\sum_i m_i\le(r+\delta)h+O_{A,\delta}(w)$, impossible for
small fixed $\delta>0$ since $w=o(N)$ uniformly in $b$. Now apply
\eqref{sandwich}.
\end{proof}

For example, take $\xi$ as in Theorem~\ref{answer}, with $m\ge3$.
The matrix
\[
                   A=\begin{pmatrix}\xi&\xi^2\\ \xi^2&\xi^3\end{pmatrix}
\]
has rank one and, for equal lengths, order $N/2+o(N)$ in every
nonzero direction. Indeed, by Corollary~\ref{arbitrary} the entries
of each row are independent with $1$ over $\E$. Thus neither row
graph contains a nonzero $\E$-point, and for either row the
intersection in \eqref{semistab} has dimension at most $\dim W-1$
when $W\ne0$. The full graph likewise contains no $\E$-line.
Nor does any $\E$-hyperplane contain it, since the first column
forces both output coefficients to vanish by independence of
$1,\xi,\xi^2$, and then both input coefficients vanish.
This proves \eqref{semistab} in all dimensions. Replacing the
upper right entry by zero makes the direction relevant
(Corollary~\ref{triangle}).

\subsection{A test for prescribed length ratios}
For prescribed limits $N_i/N\to u_i$ with $\max u_i=1$, the
preceding proof needs only one set of weights. Let $\lambda$ solve
$\sum_i(u_i-\lambda)_+=r\lambda$. Then $\Lambda_r/N\to\lambda$.
Put $a_i=(u_i-\lambda)_+$ and $I=\{i:a_i>0\}$. For an
$\E$-subspace $W$ of $\E^{r+|I|}$ put
\[
 t_W=\dim(W_\R\cap\Gamma_{A_{I,[r]}}),\qquad
 G_W=\{A_{I,[r]}x-y:(x,y)\in W_\R\}.
\]
Also put
\[
 C_W=\int_0^\infty\dim\pi_{\{i\in I:a_i>z\}}G_W\,dz .
\]
For $A\in\F^{s\times r}$ define $\gamma$ as the infimum of $c\ge0$
for which, along some sequence $B\to\infty$, one can solve
\begin{equation}\label{profbox}
 1\le|\bq|_\infty\le B^{c+o(1)},\qquad
 \dist{(A\bq)_i}\le B^{-a_i+o(1)}\quad(i\in I),\qquad\bq\in\Z^r .
\end{equation}

\begin{proposition}\label{profile}
We have $\gamma=\min_{t_W>0} C_W/t_W\le\lambda$.
If $C_W\ge\lambda t_W$ for all $W$, both orders are
$\lambda N+o(N)$ for every nonzero direction and for the full
output, uniformly in the base and direction.
\end{proposition}
\begin{proof}
Give the inputs weight $c$ and the errors on $I$ weights $-a_i$.
By \eqref{greedy} the minimum basis weight is $ct_W-C_W$, negative
for $W\ne0$ with $t_W=0$ since all active weights $a_i$ are positive.
For large $B$, zero input forces every integral output to vanish.
Thus Theorem~\ref{weighted} gives the formula for $\gamma$.
Only finitely many rank patterns occur, so the minimum is attained.
The ambient space gives $C_W=r\lambda$ and $t_W=r$.

If $C_W\ge\lambda t_W$ for all $W$, then $\gamma=\lambda$.
As in the proof of Theorem~\ref{matrixdigits}, a rank defect of
at least $\eps N$ would give \eqref{profbox} with $B=b^N$ and
$c<\lambda$, since $m_i/N\to a_i$. This proves the claim.
\end{proof}

\begin{corollary}\label{triangle}
Let $A=\left(\begin{smallmatrix}x&0\\ y&z\end{smallmatrix}\right)$
over $\F$ with both $1,x,y$ and $1,y,z$ independent over $\E$.
This includes $(x,y,z)=(\xi,\xi^2,\xi^3)$ for $\xi$ as in
Theorem~\ref{answer} with $m\ge3$.
If $N_1\le N_2$, both orders for all $v\ne0$ are
$\Lambda_2+o(N)$. If $N_1>N_2$ they are
\[
 L_b^*(v)=
 \begin{cases}N_1/2+o(N)&v_1\ne0,\\
               N_2/2+o(N)&v_1=0 .\end{cases}
\]
The estimates are uniform in the base, lengths and direction.
For the full matrix the order is the larger of the two coordinate
orders.
\end{corollary}
\begin{proof}
The zero entry gives $\omega_\infty(A)=\infty$. For $N_1\le N_2$,
pass to a subsequence with convergent length ratios. Then
$a_2\ge\lambda$ since $a_1+a_2=2\lambda$. If $t_W=1$, independence
of $1,y,z$ forces a nonzero projection of $G_W$ onto the second
row, so $C_W\ge a_2$. If $t_W=2$, then $W_\R$ contains the graph
on the active rows. Independence of $1,x,y$ applied to the first
column excludes any $\E$-hyperplane containing this graph. Hence
$W$ is the ambient space. Proposition~\ref{profile} now applies.

For $N_1>N_2$, consider the single streams $x,z$ of lengths
$N_1,N_2$. For fixed $\eps>0$ and large $N$, their Hankel matrices
have full row rank for $h>N_i/2+\eps N$ and full column rank for
$h<N_i/2-\eps N$. Indeed, the defects at $\floor{N_i/2}$ are
$o(N)$ by the proof of Theorem~\ref{matrixdigits}, trivially so
for bounded $N_i$. Translating a relation from either side to
this width would give at least $\eps N-O(1)$ independent relations.

If $v_1\ne0$, the first row forces order at least $N_1/2-o(N)$.
Above $N_1/2+\eps N$ we solve the first row and use $z$ to fit
the residual in the second. If $v_1=0$, $z$ alone gives the upper
bound. Below $N_2/2-\eps N$ the first row forces all first input
coefficients of a homogeneous recurrence to vanish, contradicting
the lower bound for $z$ in the second row. The affine estimates
follow from \eqref{sandwich}.
\end{proof}

\subsection{An error bound at equal lengths}
Suppose $N_i=N$ for every $i$ and
$\max_i\dist{(A\bq)_i}\ge c_0|\bq|_\infty^{-r/s}$ for some
$0<c_0\le1$ and all $0\ne\bq\in\Z^r$. Then the error in
\eqref{matrixbal} is $O_{r,s}(w+\log_b(1/c_0))$ with $w$ as in
Lemma~\ref{filter}. Indeed, put $h_0=\floor{sN/(r+s)}$.
If $\rho_{h_0}<rh_0$, apply the lemma to the first
$h=\floor{\rho_{h_0}/r}+1$ blocks with the same row counts.
Then $N-h_0\le rh/s+O_{r,s}(w)+\log_b(1/c_0)$, bounding the defect
in \eqref{sandwich} as required.

In particular, if $1,x_1,\ldots,x_s$ form a basis of a fixed
number field $K\subset\R$ and their rational coordinates in a fixed
basis have numerators and denominators bounded by $H$, then
\begin{equation}\label{fieldbound}
 L_b^*=\frac{sN}{s+1}+O_K\left(\sqrt{N(1+\log_b N)}+\log_b H\right).
\end{equation}
For $q\ge1$ take $p_i$ nearest to $qx_i$. By pigeonholing modulo
$q$ we find $0\ne\boldsymbol a\in\Z^s$ with
$|\boldsymbol a|_\infty\ll_s q^{1/s}$ and
$a_0=-\sum_i a_i p_i/q\in\Z$. A denominator $\ll_K H^{O_K(1)}$
makes $a_0+\sum_i a_i x_i$ a nonzero algebraic integer whose other
$s$ conjugates are $\ll_K H^{O_K(1)}q^{1/s}$. Taking norms gives
$|a_0+\sum_i a_i x_i|\gg_K H^{-C_K}q^{-1}$. Rewriting the form as
$\sum_i a_i(qx_i-p_i)/q$ yields $c_0\gg_K H^{-C_K}$.

\Needspace{12\baselineskip}
\subsection{Projective transformations of small height}\label{projective}
For fixed inputs Theorem~\ref{digitintro} follows from
\eqref{onecol} and Theorem~\ref{matrixdigits}. For varying ratios
we obtain uniformity in $M$ by including the transformed
coefficients in the lift of Lemma~\ref{lift}.

\begin{lemma}\label{moving}
Let $1,x_1,\ldots,x_s\in\F$ be independent over $\E$.
Let $M$ be as in Theorem~\ref{digitintro}, with
$\max|M_{ij}|\le B^{o(1)}$, and denote the resulting ratios by
$Y_i$. Suppose that for a fixed nonempty set $I$ and along some
sequence $B\to\infty$ there are integers $q$ satisfying
\[
   1\le |q|\le B^{c+o(1)},\qquad
       \dist{qY_i}\le B^{-y_i+o(1)}\quad(i\in I),\qquad y_i>0.
\]
Then $\sum_{i\in I}y_i\le c$.
\end{lemma}
\begin{proof}
Keep the denominator row of $M$ and the rows in $I$, renumbered
from $1$ to $k$. Clearing denominators gives a polynomial vector
$\bp(\T)$ over a number field $K$ such that $\bp(\bell)$ represents
$(1,x_1,\ldots,x_s)^{\mathsf T}$ in projective coordinates.
The entries of $\bp(\T)$ are independent over $\Q(\T)$.
Expanding in a rational basis of $K$ gives a matrix with a maximal
minor nonzero at $\bell$, hence also at $\be$ for large indices.

Choose $R$ large in \eqref{split} and pass to a subsequence with
$v_j/\log B$ convergent. For a positive limit use \eqref{split}
as stated. For a zero limit take $\be=\bell_j$ and omit $\bz$ and
$\boldsymbol\Delta$. In either case $\be$ has height $B^{o(1)}$.

Set $\boldsymbol G(\Zb)=M\bp(\be+\boldsymbol\Delta(\Zb))$.
Write $G_{i,0}$ for the term of weight zero in $G_i$. These terms are independent over $\Q$ by
the rank of $M$ and the minor condition. By clearing denominators
and taking norms, a nonzero element of $K$ of coordinate height
$B^{o(1)}$ has absolute value at least $B^{-o(1)}$. Each nonconstant
term saves a fixed power of $B$, so the same lower bound holds for
the original denominator. Taking $p_i$ nearest to $qY_i$ gives
\[
 |p_i|\le B^{c+o(1)},\qquad
         |qG_i(\bz)-p_iG_0(\bz)|\le B^{-y_i+o(1)} .
\]
Indeed, the tail contributes at most $B^{c-c_1R+o(1)}$ for some
fixed $c_1>0$.

Regard the rational coordinates of the coefficients of the $G_i$
as variables of height $B^{o(1)}$. By diagonal extraction assume
that each rational polynomial in them vanishes either eventually
or only finitely often. Modulo eventual equality, choose nested
monomial bases $\mathcal B_u$ for the rational spans of monomials
of degree at most $u$. Expanding constants in a rational basis of
$K$ shows that these bases remain independent over $K$.
Their dimensions $d_u$ grow at most polynomially, so for any
$\eta>0$ we can fix $u$ with $d_{u+1}\le(1+\eta)d_u$.

The lifted coordinates are
\[
 p_i m\bz^{\boldsymbol j},\qquad p_0=q,\quad 0\le i\le k,\quad
 m\in\mathcal B_{u+1},\quad\boldsymbol j\in[0,J]^{|S|}.
\]
Without $\bz$ the box is a singleton.
If a fixed rational relation holds infinitely often, let
$\omega(\boldsymbol j_0)$ be its least weight. Divide by
$q\bz^{\boldsymbol j_0}$ and multiply by $G_0(\bz)$. The approximation
bounds give $\sum_i\beta_i G_{i,0}=O(B^{-\gamma})$ for some
$\gamma>0$, with $\beta_i$ rational linear combinations of the
monomials at the least weight. By the choice of subsequence and
basis, some $\beta_i$ is eventually nonzero. This contradicts
independence of the $G_{i,0}$ and the norm bound.

At infinity retain the coordinates with $i=0$ and take, for each
interior $\boldsymbol j$ and $m\in\mathcal B_u$, the forms
\[
        m\bz^{\boldsymbol j}(qG_i(\bz)-p_iG_0(\bz)),
                     \qquad 1\le i\le k .
\]
Discard a boundary of fixed width to keep every shift by an
exponent of a $G_i$ in the box. The monomial bases make these
fixed algebraic forms in the lifted coordinates. In each $p_i$
block their leading parts are independent since multiplication
by $G_{0,0}$ is injective modulo eventual equality. Complete each
weight block by coordinate forms as in Lemma~\ref{lift}, using the
original coordinates at the primes in $S$. The powers of $\bz$
cancel, and the rational monomials cost $B^{o(1)}$ including
denominators outside $S$. The logarithm to base $B$ of the
product, divided by the box size, is at most
\[
 (k+1)d_{u+1}c-d_u\sum_i(c+y_i)+O_u(1/J)+o(1).
\]
The boundary term vanishes without $\bz$. If $\sum_i y_i>c$,
taking $\eta$ small and then $J$ large makes this bound negative.
By \eqref{st} a fixed rational relation holds infinitely often,
a contradiction.
\end{proof}

\begin{proof}[Proof of Theorem~\ref{digitintro}]
Apply the rank argument of Theorem~\ref{matrixdigits} to the new
streams with one input. If the rank defect were at least $\eps N$,
we could pass to a subsequence with $h/N\to c$ and $m_i/N\to y_i$,
where $\sum_i y_i>c$. Taking $B=b^N$ in \eqref{approx} and retaining
the rows with $y_i>0$ contradicts Lemma~\ref{moving}.
\end{proof}

This covers tuples in a fixed real number field that are independent
with $1$ over $\Q$ and whose rational coordinates in a fixed basis
have numerators and denominators bounded by $b^{o(N)}$. Choose a
field basis starting with $1$ and clear coordinate denominators.
Multiplying each $x_i$ by $b^{r_i}$ allows independent initial
shifts of $r_i=o(N)$ digits. The height restriction matters even
for one number, since $b^{-N}\sqrt2/2$ begins with $N$ zero digits.

\subsection{A converse for moving linear combinations}
Independence over $\E$ is necessary in Theorem~\ref{digitintro}
for varying ratios, even for one linear combination in base two.
Indeed, if $1,x_1,\ldots,x_s\in\F$ are dependent over $\E$, write
$\sum_{i=0}^s A_i(\bell)x_i=0$ with $x_0=1$, $A_i\in\Z[\T]$
and some $A_i\ne0$ for $i\ge1$. Specializing at $\bell_j$ and
clearing denominators gives integers $a_i$ of size $\exp(O(v_j))$,
not all zero for $i\ge1$, with
\[
       \left|a_0+\sum_{i=1}^s a_i x_i\right|
                            \ll\exp(O(v_j)-c v_{j+1}).
\]
Take $N=\floor{\sqrt{v_jv_{j+1}}}$ and change all signs if needed.
Then $\max|a_i|=2^{o(N)}$ and the fractional part of
$\sum_{i\ge1}a_i x_i$ lies in $[0,2^{-N})$, so both orders are zero
for this prefix. Thus independence over $\E$ characterizes the
assertion for varying ratios. By Corollary~\ref{arbitrary} the
sharp threshold for moving combinations of distinct positive
powers of $\xi$ is $s<m$.

\end{document}